\documentclass[preprint,12pt]{elsarticle}

\makeatletter
\def\ps@pprintTitle{%
	\let\@oddhead\@empty
	\let\@evenhead\@empty
	\let\@oddfoot\@empty
	\let\@evenfoot\@empty
}
\renewcommand\section{\@startsection{section}{1}{\z@}%
  {-18\p@ \@plus -6\p@ \@minus -3\p@}%
  {9\p@ \@plus 6\p@ \@minus 3\p@}%
  {\normalfont\normalsize\bfseries}}
\renewcommand\subsection{\@startsection{subsection}{2}{\z@}%
  {-12\p@ \@plus -6\p@ \@minus -3\p@}%
  {6\p@ \@plus 6\p@ \@minus 3\p@}%
  {\normalfont\normalsize\bfseries}}
\makeatother
\usepackage[T1]{fontenc}
\usepackage{lmodern}
\usepackage{array,booktabs,longtable}
\usepackage[table]{xcolor}
\usepackage{fancyhdr}
\definecolor{lightrow}{RGB}{245,248,251}
\definecolor{lightblue}{RGB}{244,248,252}
\usepackage[table]{xcolor}
\usepackage{graphicx}
\usepackage{tikz}
\usetikzlibrary{backgrounds,arrows}
\usepackage{pgfplots}
\pgfplotsset{compat=1.15}
\usepackage{mathrsfs}
\usepackage[top=2cm,bottom=2cm,left=1.5cm,right=1.5cm,headheight=14pt,headsep=0.25in,footskip=0.5in]{geometry}
\usepackage{float}
\usepackage{amsmath,amssymb,amsthm}
\usepackage{tabularx}
\usepackage{comment}
\usepackage{etoolbox}
\usepackage[colorlinks,linkcolor=blue]{hyperref}
\usepackage[nameinlink, capitalize]{cleveref}

\def\m#1#2#3{\raise 0.2ex\hbox{%         % You can change 0.2
    ${#1_{\displaystyle\textcolor{black} #2}(\textcolor{red}{#3})}$}}

\newtheorem{thm}{Theorem}[section]

\newtheorem{lem}[thm]{Lemma}
\newtheorem{cor}[thm]{Corollary}

\newtheorem{con}[thm]{Construction}
\newtheorem{ex}[thm]{Example}

\makeatletter
\newcommand\noindentafter[1]{\AfterEndEnvironment{#1}{\@afterindentfalse\@afterheading}}
\makeatother
\noindentafter{thm}\noindentafter{prop}\noindentafter{lem}\noindentafter{cor}
\noindentafter{defin}\noindentafter{rem}\noindentafter{con}\noindentafter{ex}
\noindentafter{ob}\noindentafter{nota}\noindentafter{conj}\noindentafter{proof}

\newcommand{\rmv}[1]{}

\DeclareMathOperator{\PG}{PG}

\DeclareMathOperator{\CAN}{CAN}

\DeclareMathOperator{\CA}{CA}
\DeclareMathOperator{\OA}{OA}

\DeclareMathOperator{\CPHF}{CPHF}
\DeclareMathOperator{\SCPHF}{SCPHF}
\journal{Journal of Combinatorial Theory, Series A}
\begin{document}

\begin{frontmatter}

\rmv{\title{Covering Perfect Hash Families from a Generalization of Bush's Construction of Orthogonal Arrays}
}

\title{Covering Perfect Hash Families from a Generalization of Bush's Orthogonal Array Construction}

\author[1]{Kianoosh Shokri} %% Author name

\affiliation[1]{organization={Department of Mathematics and Statistics, University of Ottawa},
            city={Ottawa},
            state={Ontario},
            country={Canada}}

\author[2]{Lucia Moura} %% Author name

\affiliation[2]{organization={School of Electrical Engineering and Computer Science, University of Ottawa},
            city={Ottawa},
            state={Ontario},
            country={Canada}}

\author[3]{Brett Stevens} %% Author name

\affiliation[3]{organization={School of Mathematics and Statistics, Carleton University},%
            city={Ottawa},
            state={Ontario},
            country={Canada}}

\begin{abstract}

A \emph{covering perfect hash family}
$\CPHF(n;k,q,t)$ is an $n\times k$ array
over $\mathbb{F}_q^t$
such that, in any $t$ columns, the entries are
linearly independent in at least one row. In this paper, we give a construction of a $\CPHF((n-1)(t-1)+1; q^n + 1, q, t)$ for any prime power $q$ with $q^n + 1 \ge t \ge 2$, and $q \ge (n-1)(t-1) + 1$. When $n = 1$, it gives the famous Bush's construction of orthogonal arrays. The construction also yields a Sherwood covering perfect hash family $\SCPHF((n-1)(t-1)+1; q^n, q, t)$. When $t =3$ and $q$ is even, we can add one extra column to the main construction. 
Covering arrays obtained from our covering perfect hash families significantly improve the best-known upper bound on covering array numbers with the same parameters.  The construction applies to 417 table values with $2 \le t \le 6$, $2 \le q \le 25$, and $1 \le k \le 10000$, and it improves 172 of them.

\end{abstract}

%% Keywords

\end{frontmatter}

%%%%%%%%%%%%%%%%%%%%%%%%%%%%%%%%%%%%%%%%%%%%%
%EDITED INTRODUCTION

\section{Introduction}
An \emph{orthogonal array}, denoted $\OA_{\lambda}(N; t, k, v)$, is an $N \times k$ array over an alphabet with $v$ symbols with the property that for any $N \times t$ subarray, each $t$-tuple from the alphabet occurs exactly $\lambda = \frac{N}{v^t}$ times as a row.
Here, $\lambda$ is the \emph{index}, and $t$ is the \emph{strength} of the orthogonal array.
If $\lambda =1$, we remove $\lambda$ from the notation and denote $\OA(N; t, k, v)$. For a book on orthogonal arrays, see~\cite{hed}.

In an array over an alphabet of $v$ symbols, a $t$-set of column indices $ \lbrace c_1, \ldots, c_t \rbrace$ is {\emph{$\lambda$-covered}} if each $t$-tuple of the alphabet occurs at least $\lambda$ times as a row of the subarray indexed by $c_1, \ldots, c_t$; we simply use \emph{covered} to denote $1$-covered. 

A \emph{covering array}, denoted by $\CA_{\lambda}(N; t, k, v)$, is an $N \times k$ array over an alphabet with $v$ symbols with the property that any $t$-set of columns is $\lambda$-covered. Here, $N$ is the \emph{size}, $\lambda$ is the index, and $t$ is the \emph{strength} of the covering array. If $\lambda =1$, we remove $\lambda$ from the notation and denote $\CA(N; t, k, v)$. The covering array number denoted by $\CAN(t, k, v)$ is the minimum $N$ for which a $\CA(N; t, k, v)$ exists. The best-known upper bounds on the covering array numbers for $2 \le t \le 6$, $2 \le q \le 25$, and $1 \le k \le 10000$ are available in covering array tables \cite{CARepository}. 
More information about covering arrays, their constructions and applications can be found in the surveys by Colbourn~\cite{Colbournsurvey2006}, and Torres-Jimenez et al.~\cite{Torressurvey2019}

A \emph{covering perfect hash family} $\CPHF_{\lambda}(n; k, q, t)$ is an $n \times k$ array of elements from $\mathbb{F}_{q}^{t}$ (equivalently the points of $\PG(t - 1, q)$) such that, for each
set $T$ of $t$ columns, there exist at least $\lambda$ rows whose entries in the columns of $T$
are linearly independent. If the vector entries all have a non-zero first coordinate
(equivalently, they are the points of the affine subspace of $\PG(t - 1, q)$) then the
CPHF is a \emph{Sherwood covering perfect hash family}, denoted by $\SCPHF_{\lambda}(n; k, q, t)$.
Covering perfect hash families are a compressed way to present certain types of covering arrays~\cite{Torressurvey2019}. \cref{cphftoCA} shows the connection between covering perfect hash families and covering arrays. 

\begin{thm} [\cite{Colbourn2022Brett}] \label{cphftoCA}
Suppose that $C$ is a $\CPHF_{\lambda}(n; k, q, t)$ and $\lambda' \leq \lambda$. Then there exists a $\CA_{\lambda'}(n(q^t  - 1)+ \lambda'; t, k, q)$; and there exists a $\CA_{\lambda'}(n(q^t  - q)+ \lambda'q; t, k, q)$
if $C$ is an $\SCPHF_{\lambda}(n; k, q, t)$.
\end{thm}

A major approach to construct orthogonal arrays, covering arrays, and covering perfect hash families employs finite fields and finite geometry~\cite{BushK, Colbourn2022Brett, Munemasa1998, Panario2020, Raaphorst2014, SM2024, ACTM2025}.  
Bush's construction~\cite{BushK} is a classic result about orthogonal arrays of index 1, which is equivalent to a Reed-Solomon code, discovered 8 years later~\cite{RS}.
\begin{thm}
[Bush's construction,  \cite{BushK}] \label{bush}
	If $q$ is a prime power and $q \geq t - 1 \geq 0$, then an $\OA(q^t; t, q + 1, q)$ exists. Moreover, for $q$ even, there exists an $\OA(q^3; 3, q + 2, q)$. 
\end{thm}

Since every orthogonal array is a covering array, and at least $q^t$ rows are required in a covering array of strength $t$ and alphabet $q$, Bush's construction implies $\CAN(t, q + 1, q)=q^t$ and 
for $q$ even,  $\CAN(3, q + 2, q)=q^3$.

In this paper, we construct new covering perfect hash families by giving a generalization of Bush's construction as our main result (\cref{maincphf} in \cref{mainresult}). Our construction gives covering arrays that improve many of the best-known upper bounds on covering array numbers with the same parameters found in tables~\cite{CARepository}. These improvements are given in \cref{impr}. 

\section{Main result} \label{mainresult}

We first give a simple lemma and a construction used in the proof of \cref{maincphf}.

Let $q$ be a prime power, and let $f$ be an irreducible polynomial of degree $n$ over $\mathbb{F}_q$ with a root $\theta \in \mathbb{F}_{q^n}$. Then $\mathbb{F}_{q^n} = \mathbb{F}_{q}(\theta)$, and \(\{1,\theta,\ldots,\theta^{n-1}\}\) forms a basis of \(\mathbb F_{q^n}\). Consequently, every \(r\in\mathbb F_{q^n}\) has a unique representation
\(
r = a_0 + a_1 \theta + a_2 \theta^2 + \cdots + a_{n-1} \theta^{n-1},
\)
where $a_i \in \mathbb{F}_q$, $0 \le i \le n-1$. For each unique representation of $r \in \mathbb{F}_{q^n}$, let $\chi_r(x) = a_0 + a_1 x + a_2 x^2 + \cdots + a_{n-1} x^{n-1} \in \mathbb{F}_q[x]$. It is clear that $\chi_r(\theta) = r$. 
\begin{lem} \label{nonzerodegree3}
    Let $r_j \in \mathbb{F}_{q^n}$, for $1 \le j \le t$, be distinct. Let $R = \{r_j : 1 \le j \le t \}$, and 
    \[
M^R_x = \begin{bmatrix}
    1 & 1 & 1  & \cdots & 1\\
    \chi_{r_1} & \chi_{r_2} & \chi_{r_3}  & \cdots & \chi_{r_t}\\
    \chi_{(r_1)^2} & \chi_{(r_2)^2} & \chi_{(r_3)^2}  & \cdots & \chi_{(r_t)^2}\\
    \vdots & \vdots & \vdots & \vdots  & \vdots\\
    \chi_{(r_1)^{t-1}} & \chi_{(r_2)^{t-1}} & \chi_{(r_3)^{t-1}} & \cdots & \chi_{(r_t)^{t-1}}
\end{bmatrix}.
\]
\begin{enumerate}
    \item Then, $D(x) = \det(M^R_x)$ is a nonzero polynomial of degree at most $(n-1)(t-1)$ over $\mathbb{F}_q$.
    \item Replacing any column of $M^R_x$ with  $\begin{bmatrix}
    0 & 0 & \cdots & 1 \\
\end{bmatrix}^T$ gives a matrix $M'$ with $D = \det(M')$ a nonzero polynomial of degree at most $(n-1)(t-2)$ over $\mathbb{F}_q$. 
\item Particularly, for $t=3$, and $q$ even, replacing any column of $M_x^R$ with $\begin{bmatrix}
    0 & 1 & 0 \\
\end{bmatrix}^T$, and 
replacing any two columns of $M_x^R$ with  $\begin{bmatrix}
    0 & 0 & 1 \\
\end{bmatrix}^T$ and  $\begin{bmatrix}
    0 & 1 & 0 \\
\end{bmatrix}^T$ gives a matrix $M''$ with $D(x) = \det(M'')$ a nonzero polynomial of degree at most $n-1$ over $\mathbb{F}_q$. 
\end{enumerate}
    
\end{lem}
\begin{proof}
    (1): For $ 1 \le i \le t-1$ and $ 1 \le j \le t$, since $(r_j)^i \in \mathbb{F}_{q^n}$, then $(r_j)^i$ can be expressed uniquely as an \(\mathbb F_q\)-linear combination of \(1,\theta,\ldots,\theta^{n-1}\). Hence, $\det(M^R_x)$ can be presented as a polynomial $D \in \mathbb{F}_q[x]$ of degree at most $(n-1)(t-1)$. Moreover, since the $r_j$ are distinct, by using the Vandermonde determinant, $D(\theta)  = \prod_{1 \le j_1 < j_2 \le t} (r_{j_2}-r_{j_1}) \neq 0$ which implies that $D(x) = \det(M^R_x)$ is not identically zero. 
    
    (2): Without loss of generality, we replace the last column with  $\begin{bmatrix}
    0 & 0 & \cdots & 1 \\
\end{bmatrix}^T$. We have 
\[
D(x) = \det(M') = \begin{vmatrix}
    1 & 1 & 1  & \cdots & 1\\
    \chi_{r_1} & \chi_{r_2} & \chi_{r_3}  & \cdots & \chi_{r_{t-1}}\\
   \chi_{(r_1)^2} & \chi_{(r_2)^2} & \chi_{(r_3)^2}  & \cdots & \chi_{(r_{t-1})^2}\\
    \vdots & \vdots & \vdots & \vdots  & \vdots\\
    \chi_{(r_1)^{t-2}} & \chi_{(r_2)^{t-2}} & \chi_{(r_3)^{t-2}} & \cdots & \chi_{(r_{t-1})^{t-2}}
\end{vmatrix}.
\]
Moreover, since $r_j$ are distinct, $D(\theta) = \prod_{1 \le j_1 < j_2 \le t-1} (r_{j_2}-r_{j_1}) \neq 0$. Therefore, $D = \det(M')$ is a nonzero polynomial of degree at most $(n-1)(t-2)$. 

(3): For the first case, without loss of generality, we replace the last column with  $\begin{bmatrix}
    0 & 1 & 0 \\
\end{bmatrix}^T$. We have 
\[
D(x) = \det(M'') = \begin{vmatrix}
    1 & 1 & 0 \\
    \chi_{r_1} & \chi_{r_2} & 1 \\
    \chi_{(r_1)^2} & \chi_{(r_2)^2} & 0 \\
\end{vmatrix}, \qquad \qquad D(\theta) = \begin{vmatrix}
     1 & 1  \\
    r_1^2 & r_2^2 \\
\end{vmatrix} = -r_1^2 + r_2^2 \neq 0. 
\] 
Since $r_1 \neq r_2$, it is clear that $\det(M'')$ is a nonzero polynomial of degree at most $n-1$.

For the second case, without loss of generality, we replace the last two columns with $\begin{bmatrix}
    0 & 0 & 1 \\
\end{bmatrix}^T$, and  $\begin{bmatrix}
    0 & 1 & 0 \\
\end{bmatrix}^T$. We have 
\[
D(x) = \det(M'') = \begin{vmatrix}
    1 & 0 & 0 \\
    \chi_{r_1} & 0 & 1 \\
    \chi_{(r_1)^2} & 1 & 0 \\
\end{vmatrix} =  1,
\]
which is a nonzero constant polynomial. 
\end{proof}
Our main construction of $\CPHF$ and covering arrays is given next. 
\begin{con} \label{gennew}
    Let $r^j \in \mathbb{F}_{q^n}$ for $0 \le j \le n-1$, and let $\alpha \in \mathbb{F}_q$. If
   \(
r^j = a_{0,j} + a_{1,j} \theta + a_{2,j} \theta^2 + \cdots + a_{n-1,j} \theta^{n-1}, 
\)
then 
\(
\chi_{r^j}(x) = a_{0,j} + a_{1,j} x + a_{2,j} x^2 + \cdots + a_{n-1,j} x^{n-1}, 
\) and 
\(
\chi_{r^j}(\alpha) = a_{0,j} + a_{1,j} \alpha + a_{2,j} \alpha^2 + \cdots + a_{n-1,j} \alpha^{n-1}. 
\)
Let 
$c_{x}(r) = \begin{bmatrix}1 & \chi_r & \chi_{r^2} & \chi_{r^3} & \cdots & \chi_{r^{t-1}}\end{bmatrix}^T$ , $ c_\alpha(r)=
\begin{bmatrix}1 & \chi_r(\alpha) & \chi_{r^2}(\alpha) & \chi_{r^3}(\alpha) & \cdots & \chi_{r^{t-1}}(\alpha) \\
\end{bmatrix}^T$. 
Let $G_x$ be the $t\times(q^n+1)$ matrix
with the first $q^n$ columns corresponding to each
$r_i\in\mathbb{F}_{q^n}$, $1\leq i\leq q^n$:

\[
G_x=
\left[
c_x(r_1)\;
c_x(r_2)\;
\cdots\;
c_x(r_{q^n})\;
\begin{matrix}
0\\
\vdots\\
0\\
1
\end{matrix}
\right].
\]

For any $\alpha \in \mathbb{F}_q$, let $G_\alpha$ be the
$t \times (q^n+1)$ matrix:
\[
G_\alpha =
\begin{bmatrix}
c_\alpha(r_1) &
c_\alpha(r_2) &
\cdots &
c_\alpha(r_{q^n}) &
\begin{matrix}
0\\
\vdots\\
0\\
1
\end{matrix}
\end{bmatrix}.
\]
Denote by $L(G_\alpha)$ the $q^t \times (q^n+1)$
array whose rows consist of all linear combinations
over $\mathbb{F}_q$ of the rows of $G_\alpha$.

Construct an array $A$ with $(n-1)(t-1)+1$ rows,
each row corresponding to a distinct
$\alpha_i \in \mathbb{F}_q$, whose entries are the
column vectors of $G_{\alpha_i}$, that is,
\[
A_{ij} =
\begin{cases}
c_{\alpha_i}(r_j),
& \begin{aligned}
1 \leq i \leq (n-1)(t-1)+1, \\
1 \leq j \leq q^n,
\end{aligned}\\[8pt]
\begin{bmatrix}
0\\
\vdots\\
0\\
1
\end{bmatrix},
& \begin{aligned}
1 \leq i \leq (n-1)(t-1)+1,\\
j=q^n+1.
\end{aligned}
\end{cases}
\]

Similarly, construct the array $X$ by vertically
concatenating the arrays $L(G_{\alpha_i})$:
\[
X =
\begin{bmatrix}
L(G_{\alpha_1})\\
L(G_{\alpha_2})\\
\vdots\\
L(G_{\alpha_{(n-1)(t-1)+1}})
\end{bmatrix}.
\]

\end{con}
 
We will show that $A$ is a CPHF and that, after
removing redundant rows from $X$, we obtain
the desired covering array.
\begin{thm} \label{maincphf}
    Let $q$ be a prime power, and let $n \ge 1$, $ q^n + 1 \ge t \ge 2$, and $q \ge (n-1)(t-1) + 1$. Then 
    \begin{enumerate}
        \item There exist  a $\CPHF((n-1)(t-1) + 1; q^n + 1, q, t)$, and consequently a $\CA(((n-1)(t-1) + 1)q^t - (n-1)(t-1); t, q^n + 1, q)$.
        \item There exist  a $\SCPHF((n-1)(t-1) + 1; q^n, q, t)$, and consequently a $\CA(((n-1)(t-1) + 1)q^t -(n-1)(t-1)q; t, q^n, q)$. 
        \item There exist  a $\CPHF(2n-1; q^n + 2, q, 3)$, and consequently a $\CA((2n - 1)q^3; 3, q^n + 2, q)$,  for $q$ even. 
    \end{enumerate}
\end{thm}

\begin{proof}
(1): Let $T=\{j_1,j_2,\ldots,j_t\}$ be a set of column
indices with $1\leq j_i\leq q^n+1$, and $R = \{ r_{j_1}, r_{j_2}, \ldots, r_{j_t} \}$ be the corresponding set of distinct elements of $\mathbb{F}_{q^n}$. 
Let $M^R_x$ be the $t\times t$ matrix consisting
of columns $j_1,j_2,\ldots,j_t$ of $G_x$.
By \cref{nonzerodegree3}, parts~(1) and~(2),
$D(x)=\det(M^R_x)$ is a non-zero polynomial
of degree at most $(n-1)(t-1)$, which can have at most
$(n-1)(t-1)$ roots in $\mathbb{F}_q$.
Thus, there exists at least one
$\alpha_i\in\mathbb{F}_q$,
$1\leq i\leq (n-1)(t-1)+1$, such that
\(
D(\alpha_i)\neq 0.
\)
Therefore, there exists an $i$ such that
\(
\{A_{i,j_1},A_{i,j_2},\ldots,A_{i,j_t}\}
\)
is linearly independent.
Since this is true for any choice of $T$, the array $A$
is a
\(
\CPHF((n-1)(t-1)+1;q^n+1,q,t).
\)
By \cref{cphftoCA}, there exists a
\(
\CA(((n-1)(t-1) + 1)q^t - (n-1)(t-1); t, q^n + 1, q),
\)
which is the array $X$ with 
$(n-1)(t-1)$ copies of the all-zero row removed.

%%%%%%%%%%%%%%%%%%%%%%%%%%%%%%%%%%%%%%%%%%%%%%%%%%%%%%%%%%

(2): Removing the last column of $A$ gives a $\SCPHF((n-1)(t-1) + 1; q^n, q, t)$ and a $\CA(((n-1)(t-1) + 1)q^t -(n-1)(t-1)q; t, q^n, q)$ which corresponds to $X$ with the last column removed and each of the $q(n-1)(t-1)$ repetitions of the all-constant rows removed. 

(3): Let $t = 3$ and $q$ even. We add $\begin{bmatrix}
    0 & 1 & 0 \\
\end{bmatrix}^T$ as a new column to $G_{x}$ in the proof of part (1). By \cref{nonzerodegree3}, part (3), $\det(M^R_x)$ is a nonzero polynomial of degree at most $2(n-1)$. Hence, $\det(M^R_{x})$ has at most $2(n-1)$ zeros. The rest of the proof is similar to the proof of part (1). Therefore, there exist  a $\CPHF(2n-1; q^n + 2, q, 3)$, and consequently a $\CA((2n - 1)q^3; 3, q^n + 2, q)$ for $q$ even. 
\end{proof}

Note that Bush's construction is a special case of \cref{maincphf} when $n=1$. 

\begin{cor} \label{ext}
     Let $q$ be a prime power, and let $n \ge 1$, $ q^n + 1 \ge t \ge 2$, and $q \ge m \ge (n-1)(t-1) + 1$. Let $\lambda = m - (n-1)(t-1)$. Then, picking $m$ distinct $\alpha \in \mathbb{F}_q$ gives
    \begin{enumerate}
        \item   A $\CPHF_{\lambda}(m; q^n + 1, q, t)$, and consequently a $\CA_{\lambda}(mq^t - m + 1; t, q^n + 1, q)$.  
        \item A $\SCPHF_{\lambda}(m; q^n, q, t)$, and consequently a $\CA_{\lambda}(mq^t - mq + q; t, q^n, q)$.   
        \item A $\CPHF_{\lambda}(m; q^n + 2, q, 3)$ for $q$ even, and consequently a $\CA_{\lambda}(mq^t - m + 1; 3, q^n + 2, q)$.  
    \end{enumerate}
\end{cor}

\begin{proof}
    By \cref{maincphf}, for any $t$ columns of at most $(n-1)(t-1)$ rows of the $\CPHF$ ($\SCPHF$) may not give a linear independent set. Therefore, for any $t$ columns, at least $\lambda$ rows have the corresponding set of linearly independent vectors. By \cref{cphftoCA}, the corresponding covering arrays follow.
\end{proof}

In \cite{Colbourn2022Brett}, CPHF and SCPHF with larger $\lambda$ are studied. \cref{ext}  shows another general construction for CPHF and SCPHF with larger $\lambda$.
\begin{ex}

Let $q = 5$, $n = 2$, and $t = 4$. Let $f(x) = x^2 + x + 2$ be an irreducible polynomial with root $\theta$ over $\mathbb{F}_q$. Let $\mathbb{F}_{q^2} = \mathbb{F}_q(\theta)$. The array $G_x$ obtained from $\cref{gennew}$ is given. \cref{maincphf} gives a $\CPHF(4; 26, 4, 5)$ which is denoted by $A$. The rows of $A$ are obtained by $G_0$, $G_1$, $G_2$, and $G_3$. 

\setcounter{MaxMatrixCols}{26}
\newsavebox{\matrixbox}
\newlength{\matrixwidth}

\newcommand{\balancedmatrix}[1]{%
    \resizebox{\matrixwidth}{!}{$#1$}%
}

\begin{center}
\setlength{\arraycolsep}{2pt}
\scalebox{0.65}{$
G_x =
\begin{bmatrix}
1 & 1 & 1 & 1 & 1 &
1 & 1 & 1 & 1 & 1 &
1 & 1 & 1 & 1 & 1 &
1 & 1 & 1 & 1 & 1 &
1 & 1 & 1 & 1 & 1 & 0\\
0 & 1 & 2 & 3 & 4 &
x & x+1 & x+2 & x+3 & x+4 &
2x & 2x+1 & 2x+2 & 2x+3 & 2x+4 &
3x & 3x+1 & 3x+2 & 3x+3 & 3x+4 &
4x & 4x+1 & 4x+2 & 4x+3 & 4x+4 & 0\\
0 & 1 & 4 & 4 & 1 &
4x+3 & x+4 & 3x+2 & 2 & 2x+4 &
x+2 & 3 & 4x+1 & 3x+1 & 2x+3 &
x+2 & 2x+3 & 3x+1 & 4x+1 & 3 &
4x+3 & 2x+4 & 2 & 3x+2 & x+4 & 0\\
0 & 1 & 3 & 2 & 4 &
4x+2 & 4x+2 & 3 & 2x+1 & 2 &
2x+1 & x+3 & 2x+1 & 1 & 4 &
3x+4 & 1 & 4 & 3x+4 & 4x+2 &
x+3 & 3 & 3x+4 & 2 & x+3 & 1
\end{bmatrix}.
$}
\end{center}

%\vspace{0.2cm}

\begin{center}
\begingroup
\setlength{\arraycolsep}{2pt}
\setcounter{MaxMatrixCols}{26}
\newcommand{\cv}[4]{%
    \begin{bmatrix}#1\\#2\\#3\\#4\end{bmatrix}%
}
\resizebox{\textwidth}{!}{$
A =
\begin{bmatrix}
% First row
\cv{1}{0}{0}{0} & \cv{1}{1}{1}{1} &
\cv{1}{2}{4}{3} & \cv{1}{3}{4}{2} &
\cv{1}{4}{1}{4} &
\cv{1}{0}{3}{2} & \cv{1}{1}{4}{2} &
\cv{1}{2}{2}{3} & \cv{1}{3}{2}{1} &
\cv{1}{4}{4}{2} &
\cv{1}{0}{2}{1} & \cv{1}{1}{3}{3} &
\cv{1}{2}{1}{1} & \cv{1}{3}{1}{1} &
\cv{1}{4}{3}{4} &
\cv{1}{0}{2}{4} & \cv{1}{1}{3}{1} &
\cv{1}{2}{1}{4} & \cv{1}{3}{1}{4} &
\cv{1}{4}{3}{2} &
\cv{1}{0}{3}{3} & \cv{1}{1}{4}{3} &
\cv{1}{2}{2}{4} & \cv{1}{3}{2}{2} &
\cv{1}{4}{4}{3} & \cv{0}{0}{0}{1}
\\[4pt]
% Second row
\cv{1}{0}{0}{0} & \cv{1}{1}{1}{1} &
\cv{1}{2}{4}{3} & \cv{1}{3}{4}{2} &
\cv{1}{4}{1}{4} &
\cv{1}{1}{2}{1} & \cv{1}{2}{0}{1} &
\cv{1}{3}{0}{3} & \cv{1}{4}{2}{3} &
\cv{1}{0}{1}{2} &
\cv{1}{2}{3}{3} & \cv{1}{3}{3}{4} &
\cv{1}{4}{0}{3} & \cv{1}{0}{4}{1} &
\cv{1}{1}{0}{4} &
\cv{1}{3}{3}{2} & \cv{1}{4}{0}{1} &
\cv{1}{0}{4}{4} & \cv{1}{1}{0}{2} &
\cv{1}{2}{3}{1} &
\cv{1}{4}{2}{4} & \cv{1}{0}{1}{3} &
\cv{1}{1}{2}{2} & \cv{1}{2}{0}{2} &
\cv{1}{3}{0}{4} & \cv{0}{0}{0}{1}
\\[4pt]
% Third row
\cv{1}{0}{0}{0} & \cv{1}{1}{1}{1} &
\cv{1}{2}{4}{3} & \cv{1}{3}{4}{2} &
\cv{1}{4}{1}{4} &
\cv{1}{2}{1}{0} & \cv{1}{3}{1}{0} &
\cv{1}{4}{3}{3} & \cv{1}{0}{2}{0} &
\cv{1}{1}{3}{2} &
\cv{1}{4}{4}{0} & \cv{1}{0}{3}{0} &
\cv{1}{1}{4}{0} & \cv{1}{2}{2}{1} &
\cv{1}{3}{2}{4} &
\cv{1}{1}{4}{0} & \cv{1}{2}{2}{1} &
\cv{1}{3}{2}{4} & \cv{1}{4}{4}{0} &
\cv{1}{0}{3}{0} &
\cv{1}{3}{1}{0} & \cv{1}{4}{3}{3} &
\cv{1}{0}{2}{0} & \cv{1}{1}{3}{2} &
\cv{1}{2}{1}{0} & \cv{0}{0}{0}{1}
\\[4pt]
% Fourth row
\cv{1}{0}{0}{0} & \cv{1}{1}{1}{1} &
\cv{1}{2}{4}{3} & \cv{1}{3}{4}{2} &
\cv{1}{4}{1}{4} &
\cv{1}{3}{0}{4} & \cv{1}{4}{2}{4} &
\cv{1}{0}{1}{3} & \cv{1}{1}{2}{2} &
\cv{1}{2}{0}{2} &
\cv{1}{1}{0}{2} & \cv{1}{2}{3}{1} &
\cv{1}{3}{3}{2} & \cv{1}{4}{0}{1} &
\cv{1}{0}{4}{4} &
\cv{1}{4}{0}{3} & \cv{1}{0}{4}{1} &
\cv{1}{1}{0}{4} & \cv{1}{2}{3}{3} &
\cv{1}{3}{3}{4} &
\cv{1}{2}{0}{1} & \cv{1}{3}{0}{3} &
\cv{1}{4}{2}{3} & \cv{1}{0}{1}{2} &
\cv{1}{1}{2}{1} & \cv{0}{0}{0}{1}
\end{bmatrix}.
$}
\endgroup
\end{center}

\noindent
\cref{maincphf} guarantees that $A$ is a covering perfect hash family since each subarray $M^R_x$ of $G_x$ with 4 columns has as a determinant a polynomial with at most 3 roots. Thus, coverage of the corresponding columns in $A$ is achieved in at least one of $G_0$, $G_1$, $G_2$, and $G_3$.  
For example, letting $R = \{r_2, r_6, r_{16}, r_{23} \}$, the array $M^R_x$ is:

\[
M^R_x =
\begin{bmatrix}
1 & 1 & 1 & 1 \\
1 & x & 3x & 4x+2 \\
1 & 4x+3 & x+2 & 2 \\
1 & 4x+2 & 3x+4 & 3x+4
\end{bmatrix}.
\]

Then, $D(x) = \det(M^R_x) = x^3 + x$, and has three roots: $0$, $2$, and $3$, so the coverage for set of columns corresponding to $\{r_2, r_6, r_{16}, r_{23} \}$ comes from $G_1$.
\end{ex}

It turns out that for $q=5$, we found with computer experiments that a CPHF with 3 rows is sufficient by constructing $A$ with $G_{x_1}, G_{x_2}, G_{x_3}$,  for any of the following choices of $\{x_1,x_2,x_3\}$:
$\{0,1,3\}$, $\{0,1,4\}$, $\{0,3,4\}$, $ \{1,3,4\}$. This means that for any $R$, $\det(M^R_x)$ has at most two roots in any of these sets. Therefore, there exist a $\CPHF(3; 26, 4, 5)$ and a $\SCPHF(3; 25, 4, 5)$, and consequently a $\CA(1873; 4, 26, 5)$ and a $\CA(1865; 4, 25, 5)$. We conducted similar experiments for $t=4$ and $n=2$ for all prime powers $q\leq 11$, but $q=5$ was the only case where such a reduction in the number of rows was possible.

\section{Improvements} \label{impr}

In this section, we list the parameters for covering arrays that are improved by \cref{gennew}. We compare the upper bounds from this construction with the best-known covering array numbers recorded in covering array tables~\cite{CARepository} for the same parameter values. Although Colbourn has maintained such tables up to November 2024, tables are currently maintained by Wagner and Simos~\cite{CARepository}; these tables also include the data for the latest release of Colbourn's tables.

Tables \ref{t3} to \ref{t6} show the 172 parameters where \cref{gennew} gives an improvement. Each table shows the improvements for a different $t$, $3\leq t \leq 6$. 
For each $q$ and $n$, our tables show the number $k$ of columns, 
and the number of rows $N_{\mathrm{new}}$, from~\cref{gennew}; they also show the previously best-known bound $N_{\mathrm{best}}$ found in~\cite{CARepository}, the difference $\Delta=N_{\mathrm{new}}-N_{\mathrm{best}}$, and the percentage of upper bound improvement $PI=(\Delta*100)/N_{\mathrm{best}}$ (negative numbers indicate a reduction on covering array upper bounds). For $k = q^n + 1$, and $k = q^n + 2$, $N_{\mathrm{new}} = ((n-1)(t-1)+1)q^t - (n-1)(t-1)$, and for $k = q^n$, $N_{\mathrm{new}} = ((n-1)(t-1)+1)q^t - (n-1)(t-1)q$. Covering array tables~\cite{CARepository} use a compact way to store known arrays without listing every possible $k$;  more specifically, given $t$ and $q$, they list consecutive pairs $(k_i,N_i)$ and $(k_{i+1}, N_{i+1})$ where $k_i<k_{i+1}$ and $N_i< N_{i+1}$, with the understanding that if $k_i<k<k_{i+1}$ the best-known bound for the covering array number for $k$ is $N_{i+1}$, since this can be obtained from the array for $(k_{i+1}, N_{i+1})$ by deleting columns. For any $k$ that appears in our tables, such that $k_i<k<k_{i+1}$ in~\cite{CARepository}, we use $N_{\mathrm{best}}=N_{i+1}$.
A table entry with ``NA'' indicates that no best-known comparison value is available. Entries marked with ``NA\(\dagger\)'' indicate cases where, despite the absence of a comparison value, our construction achieves fewer rows and more columns than the best listed construction with at most 10,000 columns. For example, for $q = 11$, $n = 4$, and $t = 4$, our construction gives a covering array with 14,642 columns and 146,401 rows, while the best-known covering array number for 10,000 columns is 244,051. 

Tables \ref{t3} to \ref{t6} show that \cref{gennew} gives higher ranges of upper bound improvement for the covering array numbers as $t$ grows. 
\cref{t3} shows reductions on these bounds of approximately $1.7\%$ to $8\%$ for $t=3$, while the improvement is more substantial for $t=4,5,6$. 
 For $t=4$, $t=5$ and $t=6$, the upper bound reductions are in the ranges $[4.3\%,37\%]$ (\cref{t4}), $[12.8\%,75\%]$ (\cref{t5}) and  $[14.26\%,85.48\%]$ (\cref{t6}), respectively.

\fontsize{8.10pt}{10.0pt}\selectfont
\setlength{\LTcapwidth}{\textwidth}
\begin{longtable}{@{}cc||rrrrr||rrrrr@{}}
\caption{Comparing covering array numbers in \cref{maincphf} with the best-know numbers in \cite{CARepository} for $t=3$.} \label{t3} \\
\hline
$q$ & $n$ & $k=q^n+1$ & $N_{\mathrm{new}}$ & $N_{\mathrm{best}}$ & $\Delta$ & PI & $k=q^n$ & $N_{\mathrm{new}}$ & $N_{\mathrm{best}}$ & $\Delta$ & PI \\
\hline
\endfirsthead
\multicolumn{12}{c}{\emph{Strength $t=3$ (continued)}} \\
\hline
$q$ & $n$ & $k=q^n+1$ & $N_{\mathrm{new}}$ & $N_{\mathrm{best}}$ & $\Delta$ & PI & $k=q^n$ & $N_{\mathrm{new}}$ & $N_{\mathrm{best}}$ & $\Delta$ & PI \\
\hline
\endhead
\hline
\endfoot
11 & 4 & 14,642 & \textbf{9,311} & 9,471 & -160 & -1.69\% & 14,641 & \textbf{9,251} & 9,471 & -220 & -2.32\% \\
\rowcolor{lightrow}
13 & 4 & 28,562 & \textbf{15,373} & 15,925 & -552 & -3.47\% & 28,561 & \textbf{15,301} & 15,925 & -624 & -3.92\% \\
16 & 4 & 65,537 & \textbf{28,666} & 30,256 & -1,590 & -5.26\% & 65,536 & \textbf{28,576} & 30,256 & -1,680 & -5.55\% \\
\rowcolor{lightrow}
17 & 4 & 83,522 & \textbf{34,385} & 36,465 & -2,080 & -5.70\% & 83,521 & \textbf{34,289} & 36,465 & -2,176 & -5.97\% \\
19 & 4 & 130,322 & \textbf{48,007} & 51,319 & -3,312 & -6.45\% & 130,321 & \textbf{47,899} & 51,319 & -3,420 & -6.66\% \\
\rowcolor{lightrow}
23 & 4 & 279,842 & \textbf{85,163} & 92,115 & -6,952 & -7.55\% & 279,841 & \textbf{85,031} & 92,115 & -7,084 & -7.69\% \\
25 & 4 & 390,626 & \textbf{109,369} & 118,825
& -9,456 & -7.96\% & 390,625 & \textbf{109,225}
& 118,825 & -9,600 & -8.08\% \\

\hline
\noalign{\vskip 3pt}

\cline{1-7}
$q$ & $n$ & $k=q^n+2$ & $N_{\mathrm{new}}$ 
& $N_{\mathrm{best}}$ & $\Delta$ & PI 
& \multicolumn{5}{c}{} \\

\cline{1-7}
\rowcolor{lightblue}
16 & 4 & 65,538 & \textbf{28,672} 
& 30,256 & -1,584 & -5.24\%
& \multicolumn{5}{c}{\cellcolor{white}} \\
%\cline{1-7}
\end{longtable}
\normalsize

\fontsize{8.10pt}{10.0pt}\selectfont
\setlength{\LTcapwidth}{\textwidth}
\begin{longtable}{@{}cc||rrrrr||rrrrr@{}}
\caption{Comparing covering array numbers in \cref{maincphf} with the best-know numbers in \cite{CARepository} for $t=4$.} \label{t4} \\
\hline
$q$ & $n$ & $k=q^n+1$ & $N_{\mathrm{new}}$ & $N_{\mathrm{best}}$ & $\Delta$ &  PI& $k=q^n$ & $N_{\mathrm{new}}$ & $N_{\mathrm{best}}$ & $\Delta$ & PI \\
\hline
\endfirsthead
\multicolumn{12}{c}{\emph{Strength $t=4$ (continued)}} \\
\hline
$q$ & $n$ & $k=q^n+1$ & $N_{\mathrm{new}}$ & $N_{\mathrm{best}}$ & $\Delta$ & PI & $k\prime=q^n$ & $N_{\mathrm{new}}$ & $N_{\mathrm{best}}$ & $\Delta$ &  PI\\
\hline
\endhead
\hline
\endfoot
\noalign{\vskip 2pt}
\rowcolor{lightrow}
8 & 3 & 513 & \textbf{28,666} & 32,152 & -3,486 & -10.84\% & 512 & \textbf{28,624} & 32,152 & -3,528 & -10.97\% \\
\noalign{\vskip 2pt}
9 & 3 & 730 & \textbf{45,921} & 51,705 & -5,784 & -11.19\% & 729 & \textbf{45,873} & 51,705 & -5,832 & -11.28\% \\
\noalign{\vskip 2pt}
\rowcolor{lightrow}
11 & 2 & 122 & \textbf{58,561} & 67,782 & -9,221 & -13.60\% & 121 & \textbf{58,531} & 69,091 & -10,560 & -15.28\% \\
\rowcolor{lightrow}
11 & 3 & 1,332 & \textbf{102,481} & 116,941 & -14,460 & -12.37\% & 1,331 & \textbf{102,421} & 116,941 & -14,520 & -12.42\% \\
\rowcolor{lightrow}
11 & 4 & 14,642 & \textbf{146,401} & NA $\dagger$ & NA & NA & 14,641 & \textbf{146,311} & NA $\dagger$ & NA & NA \\
\noalign{\vskip 2pt}
13 & 2 & 170 & \textbf{114,241} & 133,874 & -19,633 & -14.67\% & 169 & \textbf{114,205} & 136,045 & -21,840 & -16.05\% \\
13 & 3 & 2,198 & \textbf{199,921} & 256,945 & -57,024 & -22.19\% & 2,197 & \textbf{199,849} & 256,945 & -57,096 & -22.22\% \\
13 & 4 & 28,562 & \textbf{285,601} & NA $\dagger$ & NA & NA & 28,561 & \textbf{285,493} & NA $\dagger$ & NA & NA \\
13 & 5 & 371,294 & \textbf{371,281} & NA $\dagger$ & NA & NA & 371,293 & \textbf{371,137} & NA $\dagger$ & NA & NA \\
\noalign{\vskip 2pt}
\rowcolor{lightrow}
16 & 2 & 257 & \textbf{262,141} & 322,816 & -60,675 & -18.80\% & 256 & \textbf{262,096} & 315,136 & -53,040 & -16.83\% \\
\rowcolor{lightrow}
16 & 3 & 4,097 & \textbf{458,746} & 699,375 & -240,629 & -34.41\% & 4,096 & \textbf{458,656} & 683,761 & -225,105 & -32.92\% \\
\rowcolor{lightrow}
16 & 4 & 65,537 & \textbf{655,351} & NA $\dagger$ & NA & NA & 65,536 & \textbf{655,216} & NA $\dagger$ & NA & NA \\
\rowcolor{lightrow}
16 & 5 & 1,048,577 & \textbf{851,956} & NA $\dagger$ & NA & NA & 1,048,576 & \textbf{851,776} & NA $\dagger$ & NA & NA \\
\noalign{\vskip 2pt}
17 & 2 & 290 & \textbf{334,081} & 397,698 & -63,617 & -16.00\% & 289 & \textbf{334,033} & 402,577 & -68,544 & -17.03\% \\
17 & 3 & 4,914 & \textbf{584,641} & 907,408 & -322,767 & -35.57\% & 4,913 & \textbf{584,545} & 874,209 & -289,664 & -33.13\% \\
17 & 4 & 83,522 & \textbf{835,201} & NA $\dagger$ & NA & NA & 83,521 & \textbf{835,057} & NA $\dagger$ & NA & NA \\
17 & 5 & 1,419,858 & \textbf{1,085,761} & NA $\dagger$ & NA & NA & 1,419,857 & \textbf{1,085,569} & NA $\dagger$ & NA & NA \\
\noalign{\vskip 2pt}
\rowcolor{lightrow}
19 & 2 & 362 & \textbf{521,281} & 623,846 & -102,565 & -16.44\% & 361 & \textbf{521,227} & 630,667 & -109,440 & -17.35\% \\
\rowcolor{lightrow}
19 & 3 & 6,860 & \textbf{912,241} & 1,456,938 & -544,697 & -37.39\% & 6,859 & \textbf{912,133} & 1,371,421 & -459,288 & -33.49\% \\
\rowcolor{lightrow}
19 & 4 & 130,322 & \textbf{1,303,201} & NA $\dagger$ & NA & NA & 130,321 & \textbf{1,303,039} & NA $\dagger$ & NA & NA \\
\rowcolor{lightrow}
19 & 5 & 2,476,100 & \textbf{1,694,161} & NA $\dagger$ & NA & NA & 2,476,099 & \textbf{1,693,945} & NA $\dagger$ & NA & NA \\
\noalign{\vskip 2pt}
23 & 2 & 530 & \textbf{1,119,361} & 1,350,054 & -230,693 & -17.09\% & 529 & \textbf{1,119,295} & 1,362,175 & -242,880 & -17.83\% \\
23 & 3 & 12,168 & \textbf{1,958,881} & NA $\dagger$ & NA & NA & 12,167 & \textbf{1,958,749} & NA $\dagger$ & NA & NA \\
23 & 4 & 279,842 & \textbf{2,798,401} & NA $\dagger$ & NA & NA & 279,841 & \textbf{2,798,203} & NA $\dagger$ & NA & NA \\
\noalign{\vskip 2pt}
\rowcolor{lightrow}
25 & 2 & 626 & \textbf{1,562,497} & 1,890,050 & -327,553 & -17.33\% & 625 & \textbf{1,562,425} & 1,905,625 & -343,200 & -18.01\% \\
\rowcolor{lightrow}
25 & 3 & 15,626 & \textbf{2,734,369} & NA $\dagger$ & NA & NA & 15,625 & \textbf{2,734,225} & NA $\dagger$ & NA & NA \\
\rowcolor{lightrow}
25 & 4 & 390,626 & \textbf{3,906,241} & NA $\dagger$ & NA & NA & 390,625 & \textbf{3,906,025} & NA $\dagger$ & NA & NA \\
\end{longtable}
\normalsize
%\clearpage

\fontsize{7.10pt}{9.0pt}\selectfont
\setlength{\LTcapwidth}{\textwidth}
\begin{longtable}{@{}cc||rrrrr||rrrrr@{}}
\caption{Comparing covering array numbers in \cref{maincphf} with the best-know numbers in \cite{CARepository} for $t=5$.} \label{t5} \\
\hline
$q$ & $n$ & $k=q^n+1$ & $N_{\mathrm{new}}$ & $N_{\mathrm{best}}$ & $\Delta$ & PI & $k=q^n$ & $N_{\mathrm{new}}$ & $N_{\mathrm{best}}$ & $\Delta$ &  PI\\
\hline
\endfirsthead
\multicolumn{12}{c}{\emph{Strength $t=5$ (continued)}} \\
\hline
$q$ & $n$ & $k=q^n+1$ & $N_{\mathrm{new}}$ & $N_{\mathrm{best}}$ & $\Delta$ & PI & $k=q^n$ & $N_{\mathrm{new}}$ & $N_{\mathrm{best}}$ & $\Delta$ &  PI\\
\hline
\endhead
\hline
\endfoot
\noalign{\vskip 2pt}
8 & 2 & 65 & \textbf{163,836} & 187,888 & -24,052 & -12.80\% & 64 & \textbf{163,808} & 187,888 & -24,080 & -12.82\% \\
\noalign{\vskip 2pt}
\rowcolor{lightrow}
9 & 2 & 82 & \textbf{295,241} & 347,697 & -52,456 & -15.09\% & 81 & \textbf{295,209} & 347,697 & -52,488 & -15.10\% \\
\rowcolor{lightrow}
9 & 3 & 730 & \textbf{531,433} & 642,897 & -111,464 & -17.34\% & 729 & \textbf{531,369} & 642,897 & -111,528 & -17.35\% \\
\noalign{\vskip 2pt}
11 & 2 & 122 & \textbf{805,251} & 966,141 & -160,890 & -16.65\% & 121 & \textbf{805,211} & 966,141 & -160,930 & -16.66\% \\
11 & 3 & 1,332 & \textbf{1,449,451} & 5,621,970 & -4,172,519 & -74.22\% & 1,331 & \textbf{1,449,371} & 5,621,970 & -4,172,599 & -74.22\% \\
\noalign{\vskip 2pt}
\rowcolor{lightrow}
13 & 2 & 170 & \textbf{1,856,461} & 2,227,753 & -371,292 & -16.67\% & 169 & \textbf{1,856,413} & 2,227,753 & -371,340 & -16.67\% \\
\rowcolor{lightrow}
13 & 3 & 2,198 & \textbf{3,341,629} & 12,907,020 & -9,565,391 & -74.11\% & 2,197 & \textbf{3,341,533} & 12,907,020 & -9,565,487 & -74.11\% \\
\rowcolor{lightrow}
13 & 4 & 28,562 & \textbf{4,826,797} & NA $\dagger$ & NA & NA & 28,561 & \textbf{4,826,653} & NA $\dagger$ & NA & NA \\
\noalign{\vskip 2pt}
16 & 2 & 257 & \textbf{5,242,876} & 7,208,896 & -1,966,020 & -27.27\% & 256 & \textbf{5,242,816} & 7,208,896 & -1,966,080 & -27.27\% \\
16 & 3 & 4,097 & \textbf{9,437,176} & 37,740,495 & -28,303,319 & -74.99\% & 4,096 & \textbf{9,437,056} & 37,740,450 & -28,303,394 & -74.99\% \\
16 & 4 & 65,537 & \textbf{13,631,476} & NA $\dagger$ & NA & NA & 65,536 & \textbf{13,631,296} & NA $\dagger$ & NA & NA \\
\noalign{\vskip 2pt}
\rowcolor{lightrow}
17 & 2 & 290 & \textbf{7,099,281} & 9,771,889 & -2,672,608 & -27.35\% & 289 & \textbf{7,099,217} & 9,771,889 & -2,672,672 & -27.35\% \\
\rowcolor{lightrow}
17 & 3 & 4,914 & \textbf{12,778,705} & 51,109,872 & -38,331,167 & -75.00\% & 4,913 & \textbf{12,778,577} & 51,109,872 & -38,331,295 & -75.00\% \\
\rowcolor{lightrow}
17 & 4 & 83,522 & \textbf{18,458,129} & NA $\dagger$ & NA & NA & 83,521 & \textbf{18,457,937} & NA $\dagger$ & NA & NA \\
\rowcolor{lightrow}
17 & 5 & 1,419,858 & \textbf{24,137,553} & NA $\dagger$ & NA & NA & 1,419,857 & \textbf{24,137,297} & NA $\dagger$ & NA & NA \\
\noalign{\vskip 2pt}
19 & 2 & 362 & \textbf{12,380,491} & 17,071,975 & -4,691,484 & -27.48\% & 361 & \textbf{12,380,419} & 17,071,975 & -4,691,556 & -27.48\% \\
19 & 3 & 6,860 & \textbf{22,284,883} & 89,139,474 & -66,854,591 & -75.00\% & 6,859 & \textbf{22,284,739} & 89,139,474 & -66,854,735 & -75.00\% \\
19 & 4 & 130,322 & \textbf{32,189,275} & NA $\dagger$ & NA & NA & 130,321 & \textbf{32,189,059} & NA $\dagger$ & NA & NA \\
19 & 5 & 2,476,100 & \textbf{42,093,667} & NA $\dagger$ & NA & NA & 2,476,099 & \textbf{42,093,379} & NA $\dagger$ & NA & NA \\
\noalign{\vskip 2pt}
\rowcolor{lightrow}
23 & 2 & 530 & \textbf{32,181,711} & 44,774,445 & -12,592,734 & -28.12\% & 529 & \textbf{32,181,623} & 44,774,445 & -12,592,822 & -28.13\% \\
\rowcolor{lightrow}
23 & 3 & 12,168 & \textbf{57,927,079} & NA $\dagger$ & NA & NA & 12,167 & \textbf{57,926,903} & NA $\dagger$ & NA & NA \\
\rowcolor{lightrow}
23 & 4 & 279,842 & \textbf{83,672,447} & NA $\dagger$ & NA & NA & 279,841 & \textbf{83,672,183} & NA $\dagger$ & NA & NA \\
\rowcolor{lightrow}
23 & 5 & 6,436,344 & \textbf{109,417,815} & NA $\dagger$ & NA & NA & 6,436,343 & \textbf{109,417,463} & NA $\dagger$ & NA & NA \\
\rowcolor{lightrow}
23 & 6 & 148,035,890 & 135,163,183 & NA & NA & NA & 148,035,889 & \textbf{135,162,743} & NA $\dagger$ & NA & NA \\
\noalign{\vskip 2pt}
25 & 2 & 626 & \textbf{48,828,121} & 67,968,625 & -19,140,504 & -28.16\% & 625 & \textbf{48,828,025} & 67,968,625 & -19,140,600 & -28.16\% \\
25 & 3 & 15,626 & \textbf{87,890,617} & NA $\dagger$ & NA & NA & 15,625 & \textbf{87,890,425} & NA $\dagger$ & NA & NA \\
25 & 4 & 390,626 & \textbf{126,953,113} & NA $\dagger$ & NA & NA & 390,625 & \textbf{126,952,825} & NA $\dagger$ & NA & NA \\
25 & 5 & 9,765,626 & \textbf{166,015,609} & NA $\dagger$ & NA & NA & 9,765,625 & \textbf{166,015,225} & NA $\dagger$ & NA & NA \\
25 & 6 & 244,140,626 & 205,078,105 & NA & NA & NA & 244,140,625 & \textbf{205,077,625} & NA $\dagger$ & NA & NA \\
\end{longtable}
\normalsize
%\clearpage

\fontsize{7.10pt}{9.0pt}\selectfont
\setlength{\LTcapwidth}{\textwidth}
\begin{longtable}{@{}cc||rrrrr||rrrrr@{}}
\caption{Comparing covering array numbers in \cref{maincphf} with the best-know numbers in \cite{CARepository} for $t=6$.} \label{t6} \\
\hline
$q$ & $n$ & $k=q^n+1$ & $N_{\mathrm{new}}$ & $N_{\mathrm{best}}$ & $\Delta$ & PI & $k=q^n$ & $N_{\mathrm{new}}$ & $N_{\mathrm{best}}$ & $\Delta$ & PI \\
\hline
\endfirsthead
\multicolumn{12}{c}{\emph{Strength $t=6$ (continued)}} \\
\hline
$q$ & $n$ & $k=q^n+1$ & $N_{\mathrm{new}}$ & $N_{\mathrm{best}}$ & $\Delta$ & PI & $k=q^n$ & $N_{\mathrm{new}}$ & $N_{\mathrm{best}}$ & $\Delta$ &  PI\\
\hline
\endhead
\hline
\endfoot
7 & 2 & 50 & 705,889 & 705,523 & 366 & +0.05\% & 49 & \textbf{705,859} & 705,889 & -30 & 0.004\% \\
\noalign{\vskip 2pt}
\rowcolor{lightrow}
8 & 2 & 65 & \textbf{1,572,859} & 1,834,456 & -261,597 & -14.26\% & 64 & \textbf{1,572,824} & 1,834,456 & -261,632 & -14.26\% \\
\noalign{\vskip 2pt}
9 & 2 & 82 & \textbf{3,188,641} & 4,074,345 & -885,704 & -21.74\% & 81 & \textbf{3,188,601} & 4,074,345 & -885,744 & -21.74\% \\
\noalign{\vskip 2pt}
\rowcolor{lightrow}
11 & 2 & 122 & \textbf{10,629,361} & 14,011,371 & -3,382,010 & -24.14\% & 121 & \textbf{10,629,311} & 13,850,331 & -3,221,020 & -23.26\% \\
\rowcolor{lightrow}
11 & 3 & 1,332 & \textbf{19,487,161} & 120,143,600 & -100,656,439 & -83.78\% & 1,331 & \textbf{19,487,061} & 120,143,600 & -100,656,539 & -83.78\% \\
\noalign{\vskip 2pt}
13 & 2 & 170 & \textbf{28,960,849} & 38,614,381 & -9,653,532 & -25.00\% & 169 & \textbf{28,960,789} & 38,614,381 & -9,653,592 & -25.00\% \\
13 & 3 & 2,198 & \textbf{53,094,889} & 332,677,968 & -279,583,079 & -84.04\% & 2,197 & \textbf{53,094,769} & 332,677,968 & -279,583,199 & -84.04\% \\
\noalign{\vskip 2pt}
\rowcolor{lightrow}
16 & 2 & 257 & \textbf{100,663,291} & 193,100,431 & -92,437,140 & -47.87\% & 256 & \textbf{100,663,216} & 193,100,431 & -92,437,215 & -47.87\% \\
\rowcolor{lightrow}
16 & 3 & 4,097 & \textbf{184,549,366} & 1,240,460,835 & -1,055,911,469 & -85.12\% & 4,096 & \textbf{184,549,216} & 1,240,460,835 & -1,055,911,619 & -85.12\% \\
\rowcolor{lightrow}
16 & 4 & 65,537 & \textbf{268,435,441} & NA $\dagger$ & NA & NA & 65,536 & \textbf{268,435,216} & NA $\dagger$ & NA & NA \\
\noalign{\vskip 2pt}
17 & 2 & 290 & \textbf{144,825,409} & 386,201,088 & -241,375,679 & -62.50\% & 289 & \textbf{144,825,329} & 386,200,849 & -241,375,520 & -62.50\% \\
17 & 3 & 4,914 & \textbf{265,513,249} & 1,821,675,872 & -1,556,162,623 & -85.42\% & 4,913 & \textbf{265,513,089} & 1,821,675,872 & -1,556,162,783 & -85.42\% \\
17 & 4 & 83,522 & \textbf{386,201,089} & NA $\dagger$ & NA & NA & 83,521 & \textbf{386,200,849} & NA $\dagger$ & NA & NA \\
\noalign{\vskip 2pt}
\rowcolor{lightrow}
19 & 2 & 362 & \textbf{282,275,281} & 752,734,080 & -470,458,799 & -62.50\% & 361 & \textbf{282,275,191} & 752,733,811 & -470,458,620 & -62.50\% \\
\rowcolor{lightrow}
19 & 3 & 6,860 & \textbf{517,504,681} & 3,563,098,848 & -3,045,594,167 & -85.48\% & 6,859 & \textbf{517,504,501} & 3,563,098,848 & -3,045,594,347 & -85.48\% \\
\rowcolor{lightrow}
19 & 4 & 130,322 & \textbf{752,734,081} & NA $\dagger$ & NA & NA & 130,321 & \textbf{752,733,811} & NA $\dagger$ & NA & NA \\
\noalign{\vskip 2pt}
23 & 2 & 530 & \textbf{888,215,329} & 2,368,574,208 & -1,480,358,879 & -62.50\% & 529 & \textbf{888,215,219} & 2,368,573,879 & -1,480,358,660 & -62.50\% \\
23 & 3 & 12,168 & \textbf{1,628,394,769} & NA $\dagger$ & NA & NA & 12,167 & \textbf{1,628,394,549} & NA $\dagger$ & NA & NA \\
23 & 4 & 279,842 & \textbf{2,368,574,209} & NA $\dagger$ & NA & NA & 279,841 & \textbf{2,368,573,879} & NA $\dagger$ & NA & NA \\
23 & 5 & 6,436,344 & \textbf{3,108,753,649} & NA $\dagger$ & NA & NA & 6,436,343 & \textbf{3,108,753,209} & NA $\dagger$ & NA & NA \\
\noalign{\vskip 2pt}
\rowcolor{lightrow}
25 & 2 & 626 & \textbf{1,464,843,745} & 3,906,249,984 & -2,441,406,239 & -62.50\% & 625 & \textbf{1,464,843,625} & 3,906,249,625 & -2,441,406,000 & -62.50\% \\
\rowcolor{lightrow}
25 & 3 & 15,626 & \textbf{2,685,546,865} & NA $\dagger$ & NA & NA & 15,625 & \textbf{2,685,546,625} & NA $\dagger$ & NA & NA \\
\rowcolor{lightrow}
25 & 4 & 390,626 & \textbf{3,906,249,985} & NA $\dagger$ & NA & NA & 390,625 & \textbf{3,906,249,625} & NA $\dagger$ & NA & NA \\
\rowcolor{lightrow}
25 & 5 & 9,765,626 & \textbf{5,126,953,105} & NA $\dagger$ & NA & NA & 9,765,625 & \textbf{5,126,952,625} & NA $\dagger$ & NA & NA \\
\end{longtable}
\normalsize

\section*{Funding}

This work was supported by the Natural Sciences and Engineering Research Council of Canada RGPIN-2023-03890 and RGPIN 04668. 

\bibliography{Ref} 
\end{document}